\documentclass[11pt,reqno]{amsart}
\usepackage[T1]{fontenc}
\usepackage{lmodern}
\usepackage{microtype}
\usepackage[a4paper,margin=28mm]{geometry}
\usepackage{amsmath,amssymb,amsthm,mathtools,mathrsfs}
\usepackage{booktabs,longtable,array}
\usepackage{xcolor}
\usepackage[colorlinks=true,linkcolor=blue!45!black,citecolor=blue!45!black,urlcolor=blue!45!black]{hyperref}
\hypersetup{pdftitle={Minimal hyperspheres with O(p) x O(q) symmetry},pdfauthor={Qing-Ming Cheng, Junqi Lai, and Guoxin Wei}}
\numberwithin{equation}{section}
\newtheorem{theorem}{Theorem}[section]
\newtheorem{conjecture}[theorem]{Conjecture}
\newtheorem{proposition}[theorem]{Proposition}
\newtheorem{lemma}[theorem]{Lemma}
\newtheorem{corollary}[theorem]{Corollary}
\theoremstyle{definition}

\theoremstyle{remark}

\newcommand{\R}{\mathbb R}
\newcommand{\Sph}{\mathbb S}
\newcommand{\OO}{\mathrm O}
\newcommand{\dd}{\,\mathrm d}
\newcommand{\Id}{\mathrm I}

\newcommand{\norm}[1]{\left\lVert #1\right\rVert}

\allowdisplaybreaks[2]
\title[Minimal embedded hyperspheres]{Minimal embedded hyperspheres with $\OO(p)\times\OO(q)$ symmetry}
\author{Qing-Ming Cheng, Junqi Lai and Guoxin Wei}
\address{Qing-Ming Cheng \newline
\indent
Mathematical Science Research Center, \newline 
\indent Chongqing University of Technology, Chongqing 400054, P. R. China. 
\vskip 1mm
\indent
Osaka Central  Advanced Mathematical Institute \newline
\indent
Osaka Metropolitan University, Osaka 558-8585, Japan. \newline
\indent qingmingcheng@yahoo.com, chengqingming@cqut.edu.cn }
\address{Junqi Lai \newline
\indent School of Mathematics and Statistics, \newline
\indent Guilin University of Technology, Guilin, 541006 P. R. China. \newline  
\indent 2019021668@m.scnu.edu.cn }

\address{Guoxin Wei \newline
\indent   School of Mathematical Sciences, \newline 
\indent  South China Normal University, Guangzhou 510631, P. R. China. \newline 
\indent weiguoxin@tsinghua.org.cn}
\date{}

\begin{document}
\begin{abstract}
In this paper, we prove that any $\OO(p)\times\OO(q)$-equivariant, minimal embedding of $\Sph^{p+q-1}$ in $\Sph^{p+q}$ is equatorial if $p,q\geq4$. As a corollary, we confirm a conjecture of Carlotto and Schulz \cite{CS}.
\end{abstract}
\maketitle

\section{Introduction and main results}\label{sec:introduction}

The spherical Bernstein problem asks whether a minimal embedding
of $\Sph^{d-1}$ in the unit round sphere $\Sph^d$ must be equatorial. In dimension $d=3$, Almgren and Calabi proved that
every minimal immersion of $\Sph^2$ in $\Sph^3$ is equatorial
\cite{Almgren,Calabi}. W.-Y. Hsiang constructed non-equatorial embedded minimal
hyperspheres by studying invariant hypersurfaces and their generating
curves \cite{Hsiang,HsiangII}. The dependence of such constructions on
the prescribed symmetry motivates the rigidity problem.

Writting
\[
\R^{p+q+1}=\R^p_X\oplus\R^q_Y\oplus\R_z,\qquad
\Sph^{p+q}=\{(X,Y,z):|X|^2+|Y|^2+z^2=1\}
\]
with the unit round metric, the standard action is
\begin{equation}\label{eq:action}
 (A,B)\cdot(X,Y,z)=(AX,BY,z),
 \qquad (A,B)\in G_{p,q}:=\OO(p)\times\OO(q).
\end{equation}

Set $k=p+q-2$, $m=k+1=p+q-1$ and let $E=\{z=0\}\cap\Sph^{p+q}$. An embedded minimal hypersphere
means an embedded minimal hypersurface diffeomorphic to $\Sph^m$.

For $p=q=2,3$, W.-Y. Hsiang constructed infinitely many
non-equatorial embedded minimal hyperspheres for this action \cite{Hsiang}.
Carlotto and Schulz gave a further proof producing infinitely many pairwise
non-isometric examples \cite[Theorem~1.3 and Section~4]{CS}. In the same paper, Carlotto and Schulz proposed the following:

\begin{conjecture}
For $n\geq4$, any $\OO(n)\times\OO(n)$-equivariant, minimal embedding of $\Sph^{2n-1}$ in $\Sph^{2n}$ is equatorial.
\end{conjecture}

In this paper, we prove the following:

\begin{theorem}\label{thm:main}
For $p,q\geq4$, any $\OO(p)\times\OO(q)$-equivariant, minimal embedding of $\Sph^{p+q-1}$ in $\Sph^{p+q}$ is equatorial.
\end{theorem}

For the specail case, $p=q$, one has
\begin{corollary}\label{thm:main}
For $n\geq4$, any $\OO(n)\times\OO(n)$-equivariant, minimal embedding of $\Sph^{2n-1}$ in $\Sph^{2n}$ is equatorial.
\end{corollary}

Section~\ref{sec:related} describes how the spherical topology and
the prescribed action distinguish these results from other
constructions. In the orbit coordinates of Section~\ref{sec:profiles}, let
$\Theta_{p,q}(r_0)$ denote the angle at which a regular cap from
$(r_0,0)$ reaches the equator, and let $\theta_{p,q}$ be the unique
zero of $(q-1)\cot\theta-(p-1)\tan\theta$. Reflecting the southern
cap in the equator and expressing it in the exchanged block order
gives a lower cap for the ordered pair $(q,p)$. For $p,q\geq4$, the
strict inequality $\Theta_{p,q}(r_0)>\theta_{p,q}$ for all
$0<r_0<\pi/2$, applied in both orders, rules out position matching.
 Sections~\ref{sec:profiles} and~\ref{sec:geometry}
give the profile and matching equations.
Sections~\ref{sec:first-crossing}-\ref{sec:separation} give the
analytic proof for the equal-factor case. Section~\ref{sec:unequal}
treats unequal factors of dimension at least four.
The appendices give the finite inequalities.\\

\noindent {\bf AI Usage Statement.}  AI tools assisted with the preparation and revision of this manuscript. The authors take full responsibility for
the content and conclusions of this paper.

\section{Related constructions in round spheres}\label{sec:related}

W.-T. Hsiang and W.-Y. Hsiang studied the local equations at singular orbits
in compact rank two symmetric spaces \cite{HH}. W.-Y. Hsiang and Tomter
used isoparametric foliations with two point leaves to construct
infinitely many noncongruent minimal immersions of hyperspheres
\cite{HT}. The Euclidean free boundary examples of Freidin, Gulian,
and McGrath also use bi-orthogonal invariance and a weighted profile
equation \cite[Theorem~1]{FGM}.

Lai and Wei construct embedded minimal hypersurfaces of topology
$M\times\Sph^1$ from isoparametric hypersurfaces
$M\subset\Sph^d$ \cite[Theorem~1.1 and Section~3]{LW}.
For the product leaf
$M_{\theta_0}=\Sph^{p-1}(\cos\theta_0)\times
\Sph^{q-1}(\sin\theta_0)$, choose the normal pointing toward increasing
$\theta$. A signed normal displacement $\varphi$ then changes the angle
to $\theta_0+\varphi$. Their reduced
metric thus agrees, up to scale, with the weighted orbit metric
of Section~\ref{sec:profiles}
\cite[Remark~2.5]{LW}. Their periodic profiles stay in the
principal region, giving topology
$\Sph^{p-1}\times\Sph^{q-1}\times\Sph^1$.

Wang, Wang, and Zhou construct embedded minimal representatives
of $\Sph^3$, $\mathbb T^3$, and $\Sph^1\times\Sph^2$ in $\Sph^4$
\cite[Theorem~1.2 and Sections~7.1--7.4]{WWZ}. The circle they prescribe
is the suspension of the diagonal Hopf circle in
$\mathrm{SO}(2)\times\mathrm{SO}(2)$. Their min-max constructions also
use finite extensions of this circle. The orbit space has dimension
three and the quotient of the hypersurface has dimension two.

Firester and Tsiamis double free boundary minimal links to obtain
embedded $G_{p,q}$-invariant minimal hypersurfaces of topology
$\Sph^{p-1}\times\Sph^{q-1}\times\Sph^1$ for every $p,q\geq2$
\cite[Theorems~1.1 and 1.2]{FTcones}. Their graph variables are
$\sin\theta$ and $\cot r$ in our orbit coordinates. For an isoparametric
foliation with at least two distinct principal curvatures, their
construction also gives sphere bundles over the focal submanifolds
\cite[Theorems~1.1--1.3]{FTtopology}. The trivial line summand in
$S(\nu_i\oplus\underline{\R})$ gives a section, so the top
$\mathbb Z_2$-homology of the focal submanifold injects into a
middle homology group of the total space. For the product
foliation these bundles are Clifford products, and the two
ends of the doubled profile collapse the same sphere factor.
A hypersphere in the present problem instead requires one
collapse of each factor.

\section{Invariant profiles and regular cap solutions}\label{sec:profiles}

\subsection{The orbit equation}

Away from the two poles $(0,0,\pm1)$, write
\begin{equation}\label{eq:orbit-map}
\begin{gathered}
(X,Y,z)=(\sin r\cos\theta\,\xi,\sin r\sin\theta\,\eta,\cos r),\\
0<r<\pi,\quad0\leq\theta\leq\frac\pi2,
\quad\xi\in\Sph^{p-1},\quad\eta\in\Sph^{q-1}.
\end{gathered}
\end{equation}
The directions $\xi$ and $\eta$ are uniquely determined when both blocks are nonzero. Differentiating this parametrization gives, in the principal region,
\begin{equation}\label{eq:ambient-warped-metric}
g_{\Sph^{p+q}}=\mathrm dr^2+\sin^2r\,\mathrm d\theta^2
 +\sin^2r\cos^2\theta\,g_{\Sph^{p-1}}
 +\sin^2r\sin^2\theta\,g_{\Sph^{q-1}}.
\end{equation}
Indeed, the two coordinate vectors in the $(r,\theta)$ directions have squared lengths $1$ and $\sin^2r$ and are orthogonal to each other and to both sphere factors. The orbit metric is therefore
\begin{equation}\label{eq:orbit-metric}
g=\mathrm dr^2+\sin^2r\,\mathrm d\theta^2.
\end{equation}
Put $x=\sin r\cos\theta$ and $y=\sin r\sin\theta$. With $a=p-1$ and $b=q-1$ one has $k=a+b$. The principal orbit has volume
$|\Sph^a||\Sph^b|x^ay^b$. Define
\begin{equation}\label{eq:equilibrium}
 \theta_{p,q}=\arctan\sqrt{b/a},\qquad f(\theta)=b\cot\theta-a\tan\theta.
\end{equation}
This angle is the unique zero of $f$. Write the orbit volume as
$C_{p,q}V$ with $C_{p,q}=|\Sph^a||\Sph^b|\cos^a\theta_{p,q}\sin^b\theta_{p,q}$
and
\begin{equation}\label{eq:volume-density}
 V(r,\theta)=\sin^k r\,\Phi(\theta),\qquad
 \Phi(\theta)=\frac{\cos^a\theta\,\sin^b\theta}
 {\cos^a\theta_{p,q}\,\sin^b\theta_{p,q}} .
\end{equation}
In particular, $\Phi'/\Phi=f$ and $0<\Phi\leq1$ in the principal region.
If a regular profile is parametrized by arclength $s$ for
\eqref{eq:orbit-metric}, its associated hypersurface has induced metric
$\mathrm ds^2+x(s)^2g_{\Sph^{p-1}}+y(s)^2g_{\Sph^{q-1}}$.
Its area is $C_{p,q}\int V\dd s$ over the profile interval.

On an oriented profile interval, choose a smooth lift $\alpha$ of the
unit tangent angle. Then
\begin{equation}\label{eq:angle}
\dot r=\cos\alpha,\qquad
\dot\theta=\frac{\sin\alpha}{\sin r}.
\end{equation}
A dot denotes arclength differentiation. In the orthonormal frame
$e_r=\partial_r$, $e_\theta=(\sin r)^{-1}\partial_\theta$, the unit
normal is $\nu=-\sin\alpha\,e_r+\cos\alpha\,e_\theta$. For fixed
$\xi,\eta$, the meridian lies in the totally geodesic two-sphere in
$\operatorname{span}\{(\xi,0,0),(0,\eta,0),(0,0,1)\}$. Its signed
geodesic curvature, with normal $\nu$, is
\[
k_g=\dot\alpha+\cot r\sin\alpha.
\]
Indeed $\nabla_{e_r}e_r=\nabla_{e_r}e_\theta=0$,
$\nabla_{e_\theta}e_r=\cot r\,e_\theta$ and
$\nabla_{e_\theta}e_\theta=-\cot r\,e_r$.
At a point of the orbit, the $X$ and $Y$ components of $\nu$ are
$\nu(x)\xi$ and $\nu(y)\eta$. The coefficients are constant on the
orbit. Differentiating along unit vectors tangent to the two sphere
factors therefore gives the principal curvatures $-\nu(\log x)$ and
$-\nu(\log y)$, with multiplicities $a$ and $b$, respectively. With
$A_\nu=-\nabla^{\Sph}\nu$, the trace is
\[
\mathcal H=k_g-\nu(\log V)
=\dot\alpha+m\cot r\sin\alpha-\frac{f(\theta)}{\sin r}\cos\alpha.
\]
Consequently the principal part of the lift is minimal exactly when
\begin{equation}\label{eq:profile-system}
\begin{aligned}
\dot r&=\cos\alpha,\\
\dot\theta&=\frac{\sin\alpha}{\sin r},\\
\dot\alpha&=\frac{f(\theta)}{\sin r}\cos\alpha-m\cot r\sin\alpha.
\end{aligned}
\end{equation}
The relation $\mathcal H=0$ also gives the Euler equation for the
weighted length $\int V\dd s$. If the lift extends smoothly across a
singular orbit, minimality extends by continuity from the dense
principal part.

\subsection{The regular-singular initial value problem}

A lower cap is a profile at the face $\theta=0$ whose lift extends
as an embedded invariant hypersurface across the collapsing
$Y$-orbit. We orient it inward and write its initial data as
\begin{equation}\label{eq:cap-data}
 r(0)=r_0,\qquad \theta(0)=0,\qquad \alpha(0)=\frac{\pi}{2}.
\end{equation}

\begin{lemma}[Regular caps]\label{lem:regular-caps}
For $p,q\geq2$ and $0<r_0<\pi$, there is a unique germ of a minimal regular cap with data \eqref{eq:cap-data}. Its
arclength expansions are
\begin{align}
r(s)&=r_0+\frac{m}{2q}\cot r_0\,s^2+O(s^4),\label{eq:cap-r}\\
\theta(s)&=\frac{s}{\sin r_0}+O(s^3),\label{eq:cap-theta}\\
\alpha(s)&=\frac{\pi}{2}-\frac{m}{q}\cot r_0\,s+O(s^3).
\label{eq:cap-alpha}
\end{align}
Near its endpoint, $r$ is even analytic and $\cot\alpha$ is odd
analytic in signed $\theta$. The germ depends analytically on
$c=\cos r_0$ in the variables used below.
\end{lemma}

\begin{proof}
The local description at a singular orbit in
Lemma~\ref{lem:quotient-topology} uses only embeddedness and
invariance near the orbit. It gives an
even smooth $r$ in signed $\theta$ near a smooth lower cap and a
positive inward value $\dot\theta(0)=1/\sin r_0$. Thus
$\cot\alpha=r_\theta/\sin r$ is odd in $\theta$.
Set
\[
 t=\tan\theta,\quad \tau=t^2,\quad Z=\cos r,\quad
 w=\frac{\cot\alpha}{t},\qquad a=p-1,\quad b=q-1.
\]
The profile system \eqref{eq:profile-system} gives
\begin{equation}\label{eq:cap-tau-system}
\begin{aligned}
 2(1+\tau)Z_\tau&=-(1-Z^2)w,\\
 2\tau(1+\tau)w_\tau&=(1+\tau w^2)\{mZ-(b-a\tau)w\}-(1+\tau)w.
\end{aligned}
\end{equation}
Indeed $Z_\theta=-(1-Z^2)\cot\alpha$ and
$(\cot\alpha)_\theta=(1+\cot^2\alpha)(mZ-f\cot\alpha)$.
The bounded even quotient $w$ in signed $t$ is continuous at
$\tau=0$ and has $\tau w_\tau\to0$. Equation
\eqref{eq:cap-tau-system} forces $Z(0)=c$ and $w(0)=mc/q$.

Write the second equation in the form
$2\tau w_\tau=mZ-qw+\tau H$ with
\begin{equation}\label{eq:common-H}
 H(\tau,Z,w)=
 \frac{(w^2-1)(mZ-bw)+aw(1+\tau w^2)}{1+\tau}.
\end{equation}
The bounded solution satisfies the integral equations
\begin{align}
 Z(\tau)&=c-\frac{\tau}{2}\int_0^1
    \frac{(1-Z(u\tau)^2)w(u\tau)}{1+u\tau}\dd u,
       \label{eq:volterra-z}\\
 w(\tau)&=\frac12\int_0^1u^{q/2-1}
    \{mZ(u\tau)+u\tau H(u\tau,Z(u\tau),w(u\tau))\}\dd u.
       \label{eq:volterra-w}
\end{align}
For the second equation the integrating factor is $\tau^{q/2}$,
so boundedness sets the integration constant at zero. Conversely,
differentiation after replacing $u\tau$ by the integration variable
recovers \eqref{eq:cap-tau-system} for $\tau>0$.

Fix $p,q$ and
put $\varepsilon=q/(4m)$. Use the ball
$\norm{Z-c}_\infty\leq\varepsilon$,
$\norm{w-mc/q}_\infty\leq1$ on a small complex disc $|\tau|\leq R$,
with $c$ in a bounded complex disc about the prescribed real value.
The functions in the integrands and their first derivatives in
$(Z,w)$ are uniformly bounded on these balls for $R<1/2$.
The first component differs from $c$ by $O(R)$, and the second
differs from $mc/q$ by at most $m\varepsilon/q+O(R)$.
In the norm $\max(\norm{\Delta Z}_\infty/\varepsilon,
\norm{\Delta w}_\infty)$ the two row bounds are $O(R)$ and
$m\varepsilon/q+O(R)$, respectively. Thus for small $R$ this is a
self-map and a contraction. Holomorphic iteration gives a fixed
point analytic in $(\tau,c)$ in the interior, real on real data.
On a real interval the same estimates give uniqueness among
continuous fixed points in the ball. Any smooth cap produces a
bounded solution of these integral equations in that ball after
shrinking its interval. This proves local uniqueness in the smooth
geometric class.

The fixed point reconstructs an analytic even $r$ and an odd
$\cot\alpha$ in signed $\theta$. The leading terms are
\begin{equation}\label{eq:theta-cap-expansions}
 r=r_0+\frac{m}{2q}\sin r_0\cos r_0\,\theta^2+O(\theta^4),\qquad
 \cot\alpha=\frac{m\cos r_0}{q}\theta+O(\theta^3).
\end{equation}
The signed collapsing radius $\sin r\sin\theta$ is odd analytic
with derivative $\sin r_0>0$ at zero, so it has an odd analytic
inverse. Consequently the lift is a smooth radial graph in the
$Y$-block over the singular orbit, as in
\eqref{eq:cap-slice-graph}. This is an embedding, since $(X/|X|,Y)$
is a smooth inverse on its image. Its principal part is minimal
by the profile system and is dense, so minimality extends to the
cap. Finally $\dd s/\dd\theta=\sin r\sqrt{1+\cot^2\alpha}$ is
even analytic and positive near the endpoint. Its integral and
odd inverse give \eqref{eq:cap-r}--\eqref{eq:cap-alpha}.
\end{proof}

\subsection{Arrival at the equator and the first angular crossing}

\begin{lemma}[Northern continuation]\label{lem:northern-continuation}
Every lower cap with $p,q\geq2$ and $0<r_0<\pi/2$ reaches the
equator in finite arclength. Along the principal segment through
its first equatorial point one has
$\dot r>0$, $0<\theta<\pi/2$ and
$-\pi/2<\alpha<\pi/2$. Its arrival angle $\Theta_{p,q}(r_0)$
is continuous in $r_0$.
\end{lemma}

\begin{proof}
Let $K=\Phi(\theta)\cos\alpha$, where $\Phi$ in
\eqref{eq:volume-density} has maximum one. By
\eqref{eq:profile-system},
\begin{equation}\label{eq:K-arclength}
 \dot K=m\cot r\,\sin^2\alpha\,\Phi(\theta).
\end{equation}
The leading terms at the cap make $K>0$ for small $s>0$.
Fix such an $s$ and let $K_0>0$ be its value. During further
northern continuation $K\geq K_0$, so both $\cos\alpha$ and
$\Phi$ are at least $K_0$. Thus the angle is separated from
both faces, and $\alpha$ in the chosen branch is separated from
$\pm\pi/2$. The regular system continues in the resulting
compact region up to $r=\pi/2$ \cite[Corollary~2.16]{Tes}.
The inequality $\dot r\geq K_0$ forces arrival there in finite
arclength and gives transversality. Analytic dependence at a
small common positive $\theta$ and regular ODE dependence
up to the transverse equatorial crossing prove continuity
of the arrival angle.
\end{proof}

Write $S=\sin r$, $C=\cos r$ on a northern cap. Put
\[
 x=\log\tan r,\qquad \rho=C^2,\qquad h=C\tan\alpha,\qquad J=\rho+h^2,
\]
so $\dd r/\dd x=SC$. Equation \eqref{eq:profile-system} gives
\begin{equation}\label{eq:h-system}
 \rho_x=-2\rho(1-\rho),\qquad \theta_x=h,\qquad
 h_x=-(1-\rho)h+J(f-mh).
\end{equation}
The expansion \eqref{eq:theta-cap-expansions} gives
$h=q/(m\theta)+O(\theta)$.

\begin{lemma}[First crossing of the equilibrium angle]\label{lem:first-crossing}
For $p,q\geq2$, a northern lower cap first reaches
$\theta_{p,q}$ at some $r_1\in(r_0,\pi/2)$. It is strictly
increasing in $\theta$ before that crossing, and
$\theta_r(r_1)>0$.
\end{lemma}

\begin{proof}
Before the first crossing, a first zero of $h$ would have
$h_x=\rho f>0$, contradicting approach from positive values.
With $D=f-mh$, differentiation gives
\[
D_x+mJD=\{f'(\theta)+m(1-\rho)\}h.
\]
Since $-f'\geq(\sqrt{p-1}+\sqrt{q-1})^2>m$ by
Cauchy--Schwarz, the right side is negative. The cap has
$D=-1/\theta+O(\theta)$, so $D$ stays negative while
$\theta<\theta_{p,q}$. Hence
$h>f/m\geq\mu(\theta_{p,q}-\theta)$ with
$\mu=(\sqrt{p-1}+\sqrt{q-1})^2/m>1$.
If there were no crossing before the equator, integration
would give $\theta_{p,q}-\theta=O(\cot^\mu r)$. Since $\mu>1$
and the radial graph is smooth at the equator, the arrival would
have $\theta=\theta_{p,q}$ and $\theta_r=0$. Ordinary uniqueness
in the radial graph equations then gives the constant-angle solution.
The same uniqueness excludes a tangential first crossing
in the interior. This proves all assertions.
\end{proof}

\section{The geometric reduction}\label{sec:geometry}

We first determine the quotient using the group action and spherical topology. Minimality is then used to locate the two caps in opposite hemispheres and to identify the two shooting solutions. Throughout this section $p,q\geq2$.

\subsection{The topology of the quotient}

\begin{lemma}[Opposite-face caps]\label{lem:quotient-topology}
Let $\Sigma\subset\Sph^{p+q}$ be an embedded $G_{p,q}$-invariant hypersurface diffeomorphic to $\Sph^m$. Then $\Sigma$ avoids the two poles. Its quotient is represented by a compact embedded interval in the orbit space, with one endpoint on $\theta=0$ and the other on $\theta=\pi/2$. The interval is orthogonal to the corresponding face at each endpoint. The singular orbit neighborhoods are diffeomorphic to $\Sph^{p-1}\times B^q$ and $\Sph^{q-1}\times B^p$, respectively.
\end{lemma}

\begin{proof}
The diffeomorphism with $\Sph^m$ makes $\Sigma$ compact and without boundary.
Define
\[
\pi(X,Y,z)=(|X|,|Y|,z),\qquad
\mathcal Q=\{(x,y,z):x,y\geq0,\ x^2+y^2+z^2=1\},
\qquad\Gamma=\pi(\Sigma).
\]
The fibers of $\pi$ are exactly the $G_{p,q}$-orbits: the two orthogonal groups act transitively on the spheres of the prescribed radii, and a zero block is fixed. Consequently $\pi$ induces a continuous bijection $\Sigma/G_{p,q}\to\Gamma$. It is a homeomorphism because its domain is compact and its target is Hausdorff.

\emph{The poles.}
For every $P\in\Sigma$, invariance gives $T_P(G_{p,q}P)\subset T_P\Sigma$, and $T_P\Sigma$ is invariant under the stabilizer $(G_{p,q})_P$.
At a pole, the ambient tangent representation is $\R_X^p\oplus\R_Y^q$. If $W$ is an invariant subspace, the projections associated with $(-\Id,\Id)$ give
\[
W=(W\cap\R_X^p)\oplus(W\cap\R_Y^q).
\]
Each standard representation is irreducible since the orbit of any nonzero vector spans its block. Thus $\dim W$ belongs to $\{0,p,q,p+q\}$, whereas $\dim T_P\Sigma=p+q-1$. No pole belongs to $\Sigma$.

\emph{The tangent representation at a singular orbit.}
Let $P=(c\xi_0,0,z_0)\in\Sigma$, where $c=\sqrt{1-z_0^2}>0$. Its stabilizer is $\OO(p-1)\times\OO(q)$, where the first factor fixes $\xi_0$. We have
\[
T_P\Sph^{p+q}=E\oplus V_Y\oplus F,
\]
where
\[
E=\{(u,0,0):u\perp\xi_0\}=T_P(G_{p,q}P),\quad
V_Y=\{(0,v,0):v\in\R^q\},\quad
F=\R(z_0\xi_0,0,-c).
\]
This is an orthogonal decomposition. The second factor acts in the standard way on $V_Y$ and trivially on $F$. The invariant orthogonal complement
$W=T_P\Sigma\cap E^\perp$ has dimension $q$ and lies in $V_Y\oplus F$.
The element $(\Id,-\Id)$ splits it as
$W=(W\cap V_Y)\oplus(W\cap F)$.
The possible dimensions of these two summands are $0$ or $q$, and $0$ or $1$, respectively. Since $q\geq2$, we obtain
\begin{equation}\label{eq:singular-tangent}
T_P\Sigma=E\oplus V_Y.
\end{equation}

\emph{A neighborhood of the singular orbit.}
On $X\ne0$ use the diffeomorphism
\[
\Psi(\xi,y,t)=\bigl(\sqrt{1-|y|^2-t^2}\,\xi,y,t\bigr),
\qquad \xi\in\Sph^{p-1},\quad |y|^2+t^2<1.
\]
Its inverse is $(X,Y,z)\mapsto(X/|X|,Y,z)$. At $(\xi_0,0,z_0)$ the $y$-directions belong to $T_P\Sigma$, while
\[
\partial_t\Psi=(-z_0\xi_0/c,0,1)
\]
does not belong to $T_P\Sigma$ by \eqref{eq:singular-tangent}.
A local defining function for the embedded hypersurface and the implicit function theorem therefore give, on the fixed section $\xi=\xi_0$, a unique smooth graph $t=h(y)$ with
$h(0)=z_0$ and $Dh(0)=0$.
The first orthogonal group acts transitively on $\xi$ without changing $(y,t)$. Thus the same graph describes an entire orbit neighborhood:
\begin{equation}\label{eq:cap-slice-graph}
(\xi,y)\longmapsto
\bigl(\sqrt{1-|y|^2-h(y)^2}\,\xi,y,h(y)\bigr),
\qquad (\xi,y)\in\Sph^{p-1}\times B^q_\varepsilon.
\end{equation}
The inverse is $(X/|X|,Y)$, and the square root is positive after the neighborhood is reduced. This proves the asserted smooth product neighborhood.

The second orthogonal group and uniqueness of the graph imply $h(By)=h(y)$. For a fixed unit vector $\eta_0$, the function $h_0(u)=h(u\eta_0)$ is smooth and even on $(-\varepsilon,\varepsilon)$. Hence $h_0'(0)=0$ and $h(y)=h_0(|y|)$. The local quotient is the half-interval
\begin{equation}\label{eq:cap-quotient-curve}
u\longmapsto(x_0(u),u,h_0(u)),\qquad
x_0(u)=\sqrt{1-u^2-h_0(u)^2},\qquad 0\leq u<\varepsilon.
\end{equation}
Its derivative at zero is $(0,1,0)$, since $x_0'(0)=h_0'(0)=0$.
The signed section gives one local branch with a nonzero endpoint
tangent, and $u$ is a boundary coordinate on that branch.
In orbit coordinates,
\[
r(u)=\arccos h_0(u),\qquad
\theta(u)=\arctan\frac{u}{x_0(u)},\qquad
r'(0)=0,\quad\theta'(0)=\frac1c.
\]
These expressions are smooth because $c>0$. The tangent is therefore orthogonal to $\theta=0$ for \eqref{eq:orbit-metric}. At $X=0$ the same argument, with the two blocks relabelled, uses $\pi/2-\theta$ and proves orthogonality to the other face. Relabelling the argument does not require any additional symmetry of $\Sigma$.

\emph{The principal region.}
When $X,Y\ne0$, the stabilizer is $\OO(p-1)\times\OO(q-1)$ and the orbit has dimension $k$. The coordinates \eqref{eq:orbit-map} give a product of the open orbit rectangle with $\Sph^{p-1}\times\Sph^{q-1}$. At a fixed pair of directions, the two-dimensional horizontal section complements the orbit tangent space; the stabilizer acts trivially on this complement. Since $T_P\Sigma$ contains the orbit tangent space, a nonzero local defining differential for $\Sigma$ is nonzero on the horizontal section. Its zero set there is a smooth embedded curve by the implicit function theorem. Invariance identifies this curve with $\Gamma$ locally. There are no other stabilizer types in this region.

It follows that $\Gamma$ is a compact connected smooth one-dimensional manifold with boundary, embedded in $\mathcal Q$ away from the poles. Its boundary is exactly its intersection with the two singular faces. Hausdorffness and second countability follow from $\Gamma\subset\R^3$. The classification of compact connected one-dimensional manifolds gives a circle or a closed interval \cite[Proposition~9.14]{Ben}.

\emph{The homological obstruction.}
If $X$ were nonzero everywhere on $\Sigma$, there would be a smooth map
\[
P_X:\Sigma\longrightarrow\Sph^{p-1},\qquad P_X(X,Y,z)=X/|X|.
\]
Fix $(X_0,Y_0,z_0)\in\Sigma$. Invariance gives the smooth section
\[
s_X(\xi)=(|X_0|\xi,Y_0,z_0)\in\Sigma,
\qquad P_X\circ s_X=\operatorname{id}_{\Sph^{p-1}}.
\]
The explicit formula defines $s_X$ without any continuous choice of an orthogonal matrix. Functoriality of integer homology would then make
$H_{p-1}(\Sph^{p-1};\mathbb Z)=\mathbb Z$ a direct summand of
$H_{p-1}(\Sigma;\mathbb Z)=0$, a contradiction; the latter equality follows from $\Sigma\cong\Sph^m$ and $0<p-1<m$ \cite[Corollary~2.14]{Hat}.
Thus $\Sigma$ meets $X=0$, and the identical argument for $P_Y$ proves that it meets $Y=0$.

Since $\Gamma$ meets both singular faces, it has nonempty boundary
and is therefore an interval. Each face contains one of its two
endpoints.
\end{proof}

\subsection{The equatorial level and the two-piece theorem}

We use $\Delta=\operatorname{div}\nabla$. For the position vector $F$ of a minimal hypersurface $\Sigma^m\subset\Sph^{m+1}$, the Euclidean second fundamental form is the spherical second fundamental form minus $\langle\cdot,\cdot\rangle F$. Taking its trace gives $\Delta_\Sigma F=-mF$. Hence the height satisfies
\begin{equation}\label{eq:height-eigenfunction}
\Delta_\Sigma z+mz=0.
\end{equation}

\begin{lemma}[Equatorial cap and transversality]\label{lem:equatorial-cap}
Let $\Sigma$ be an embedded $G_{p,q}$-invariant minimal hypersphere. If one cap has $r=\pi/2$, then $\Sigma$ is the equator. If $\Sigma$ is not the equator, its height has zero as a regular value and every intersection of its interior profile with $r=\pi/2$ is transverse.
\end{lemma}

\begin{proof}
For $r_0=\pi/2$, the constant functions $Z=w=0$ solve
\eqref{eq:volterra-z}--\eqref{eq:volterra-w}. By
Lemma~\ref{lem:regular-caps} the lower cap with these data lies in
$E$. For an upper cap the same argument applies after interchanging
the blocks.

At an interior point with $r=\pi/2$ and $\dot r=0$, the data
in \eqref{eq:profile-system} give $\cos\alpha=0$. The solution
with $r=\pi/2$ and $\alpha$ constant has these data. Ordinary
uniqueness extends the equatorial profile along the connected
principal interval. Thus either a cap at $r=\pi/2$ or a nontransverse
interior intersection implies $\Sigma\subset E$. Since the
embedding into $E$ has equal-dimensional source and target,
its image is open and, by compactness, closed. The connectedness of
$E$ gives $\Sigma=E$.

For a nonequatorial $\Sigma$, it follows that every zero of $z$ is
on a principal orbit and satisfies $\dot r\ne0$. At such a point
$\dot z=-\sin r\,\dot r\ne0$, so zero is a regular value of the
height on $\Sigma$.
\end{proof}

\begin{theorem}[Choe--Soret {\cite[Theorem~1.2, p.~271]{ChoeSoret}}]\label{thm:two-piece}
Let $M^d\subset\Sph^{d+1}$ be a closed embedded minimal
hypersurface, $d\geq2$, and let $P$ be a great sphere. If $M\ne P$, then
the intersection of $M$ with each of the two open hemispheres bounded by $P$
is connected.
\end{theorem}

For a transverse cut one can also apply the hemisphere intersection theorem
of Naff and Zhu \cite[Theorem~4]{NZ} to the closures of two components.

\begin{lemma}[A unique equatorial crossing]\label{lem:unique-crossing}
If $\Sigma$ is an embedded $G_{p,q}$-invariant minimal hypersphere other than the equator, both $\Sigma\cap\{z>0\}$ and $\Sigma\cap\{z<0\}$ are nonempty and connected. Its quotient profile crosses $r=\pi/2$ exactly once, and its two caps lie in opposite open hemispheres.
\end{lemma}

\begin{proof}
Integrating \eqref{eq:height-eigenfunction} gives $\int_\Sigma z\dd\mu=0$.
Since $\Sigma\ne E$, the height takes both signs. Theorem~\ref{thm:two-piece}
gives connectedness of both sign sets, hence also of their images in the
quotient interval of Lemma~\ref{lem:quotient-topology}. By
Lemma~\ref{lem:equatorial-cap}, neither endpoint is a zero and each interior
zero is simple. These zeros are finite by compactness. Two successive zeros
would separate two subintervals of the same sign, contradicting connectedness
of that sign set. Thus the profile crosses the equator exactly once and
its endpoints have opposite signs.
\end{proof}

\subsection{Matching two regular caps}

\begin{proposition}[Equatorial matching]\label{prop:matching}
Let $\Sigma$ be an embedded $G_{p,q}$-invariant minimal hypersphere.
If $\Sigma\ne E$, there exist $r_N,r_S\in(0,\pi/2)$ such that
\begin{equation}\label{eq:matching}
 \Theta_{p,q}(r_N)+\Theta_{q,p}(r_S)=\frac{\pi}{2}.
\end{equation}
\end{proposition}

\begin{proof}
By Lemmas~\ref{lem:quotient-topology} and~\ref{lem:unique-crossing}, the
profile has one endpoint on each face and crosses $E$ exactly once.
After reflection across $E$ if necessary, the endpoint on $\theta=0$
is $(r_N,0)$ in the northern hemisphere. Write $\theta_E$ for the angle
at the crossing. By uniqueness of the regular cap
(Lemma~\ref{lem:regular-caps}) and of its continuation in the principal
region (Lemma~\ref{lem:northern-continuation}),
$\theta_E=\Theta_{p,q}(r_N)$.

Write the southern endpoint as $(\pi-r_S,\pi/2)$. Reflect the southern
arc across $E$ and exchange the two coordinate blocks. In the block
order $(q,p)$ the orbit coordinates are $(\pi-r,\pi/2-\theta)$.
The transformed arc starts at $(r_S,0)$ and reaches $E$ at angle
$\pi/2-\theta_E$. The same uniqueness gives
$\Theta_{q,p}(r_S)=\pi/2-\theta_E$, proving~\eqref{eq:matching}.
\end{proof}

\section{First angular crossing for equal factors}\label{sec:first-crossing}

We introduce phase variables for an arbitrary ordered pair $(p,q)$.
Set $\theta_*=\theta_{p,q}$, $\delta=(p-q)/k=\cos(2\theta_*)$ and
$g=\cos(2\theta)-\delta$. Since $f=k g/\sin(2\theta)$, the variables
\[
 v=h\sin(2\theta),\qquad R=g/v,\qquad W=h^2
\]
satisfy $g_x=-2v$ and $f/h=kR$. On the principal segment through
the first angular crossing $r_1$, they are well defined because
$v>0$ by Lemma~\ref{lem:first-crossing}. From~\eqref{eq:h-system} we obtain
\begin{align}
 J_x&=-2J\bigl[1-J+(k+2-kR)W\bigr],\label{eq:J-system}\\
 R_x&=-2+R+kJR(1-R)+RW(1-2R-2\delta/v).\label{eq:R-system}
\end{align}
The first identity follows by differentiating $J=\rho+h^2$. The
second follows by differentiating $R=g/v$, using
$v_x=-(1-\rho)v+J(kR-m)v+2(g+\delta)W$. The bracket in
\eqref{eq:J-system} is also $1-\rho+(m-f/h)W$. The sign of $f-mh$
in the proof of Lemma~\ref{lem:first-crossing} therefore gives
$J_x<0$ before $r_1$. At the cap, $h=q/(m\theta)+O(\theta)$ gives
\begin{equation}\label{eq:phase-cap-limits}
 J\longrightarrow+\infty,\qquad
 v\longrightarrow\frac{2q}{m},\qquad
 R\longrightarrow\frac{m(q-1)}{kq}.
\end{equation}
At $r_1$ we have $R=0$ and $J=J_1$, where
$J_1=\cos^2r_1/\cos^2\alpha(r_1)$.

\begin{proposition}[First angular crossing]\label{prop:first-crossing}
Let $p=q=n\geq4$ and put $\chi=\cos(2\theta)$. At the first zero $r_1$
of $\chi$ on a northern lower cap,
\begin{equation}\label{eq:first-crossing-bound}
 \chi_r(r_1)<0,\qquad
 0<\alpha(r_1)<\frac{\pi}{2},\qquad
 J_1<t_n:=\frac{3}{2(n-1)}.
\end{equation}
\end{proposition}

\begin{proof}
Lemma~\ref{lem:first-crossing} gives the first two inequalities.
With $\delta=0$, put $\widehat J=(1-\chi^2)J$. The identities
$J=\widehat J(1+R^2W)$ and $(\log(1-\chi^2))_x=4RW$ give
\begin{align}
 R_x&=F+WR(1-R^2+RF),\qquad
 F=-2+R+k\widehat JR(1-R),\label{eq:phase-equal-R}\\
 \widehat J_x&=-2\widehat J(1-\widehat J)
  -2\widehat JW\bigl((k+2)(1-R)-\widehat JR^2\bigr).
 \label{eq:phase-equal-J}
\end{align}
The cap limit of $R$ is $(k+1)/(k+2)<1$. At $R=1$ the first
equation gives $R_x=-1-W<0$, so $R$ cannot first reach $1$ from
below. Thus $0\leq R<1$ up to $r_1$.

On this interval compare $\widehat J$ with
\[
 j_k(R)=\frac{3(2-R)}{2k(1-R)}.
\]
At the cap, $\widehat J\to ((k+2)/(k+1))^2\leq64/49$, whereas
$j_k((k+1)/(k+2))=3(k+3)/(2k)>3/2$. Thus $\widehat J<j_k(R)$
initially. On the graph $\widehat J=j_k(R)$, we have
$F=-(R-2)(3R-2)/2$. Substituting this value in
\eqref{eq:phase-equal-R}--\eqref{eq:phase-equal-J} and writing
$\eta=1-R$ gives
\begin{align*}
 (\widehat J-j_k(R))_x
 &=-\frac{3}{4k^2\eta^2}
   \bigl((k-6)(2-R)^2+W\,P_k(\eta)\bigr),\\
 P_k(\eta)
 &=(k-6)+(4k^2+4k+12)\eta^2
    +\eta^3\bigl(4k^2+14k-(3k+6)\eta\bigr).
\end{align*}
This derivative is strictly negative since $k\geq6$, $0<\eta\leq1$,
and $W>0$. A first contact would have nonnegative derivative, so the
strict inequality persists up to and including $r_1$. At that point
$R=\chi=0$, and $J_1=\widehat J(r_1)<j_k(0)=3/k=t_n$.
\end{proof}

\section{The angular equation and the distance between zeros}\label{sec:return}

We record an estimate for linear equations with nonnegative damping,
then apply it to a change of angular variable common to all $(p,q)$.

\begin{lemma}[Distance between consecutive zeros]\label{lem:return}
Let $y\in C^2([t_0,t_2])$ solve $y''+d(t)y'+c(t)y=0$, where
$d,c$ are continuous, $0\leq d(t)\leq D_*$ and $c(t)\leq\omega^2$
for constants $D_*\geq0$ and $\omega>0$. Suppose
$y(t_0)=y(t_2)=0$, $y'(t_0)>0$, and $y>0$ on $(t_0,t_2)$. Then
\begin{equation}\label{eq:return-bound}
 t_2-t_0\geq\frac{\pi}{2\omega}
       +\frac{\pi^2}{2(\pi\omega+D_*)}.
\end{equation}
\end{lemma}

\begin{proof}
Uniqueness for the linear equation gives $y'(t_2)<0$ and ensures
that the vector $(y',\omega y)$ never vanishes. Its continuous
Pr\"ufer angle $\varphi=\arg(y'+i\omega y)$ lies in $[0,\pi]$ and
has endpoint values $0$ and $\pi$. The angular derivative is
\[
 \varphi'=\omega\cos^2\varphi+\frac{c}{\omega}\sin^2\varphi
              +d\sin\varphi\cos\varphi
 \leq\omega+D_*[\sin\varphi\cos\varphi]_+,
 \qquad [u]_+=\max(u,0).
\]
The primitive of the reciprocal of the positive function on the
right, composed with $\varphi$, has derivative at most one.
Integration from $t_0$ to $t_2$ yields
\[
 t_2-t_0\geq\frac{\pi}{2\omega}
       +\int_0^{\pi/2}\frac{\dd\psi}{\omega+D_*\sin\psi\cos\psi}.
\]
Cauchy--Schwarz bounds the integral from below by
$(\pi/2)^2/(\pi\omega/2+D_*/2)$, proving~\eqref{eq:return-bound}.
\end{proof}

\subsection{The transformed angular equation}\label{subsec:transform}

Define $\mathcal V=-\log\Phi$ and
\begin{equation}\label{eq:angular-change}
 U(\theta)=\int_{\theta_*}^{\theta}e^{\mathcal V(\eta)}\dd\eta,
 \qquad
 \mathcal C(\theta)=\frac{\mathcal V'(\theta)e^{\mathcal V(\theta)}}
                         {U(\theta)},
 \qquad \mathcal C(\theta_*)=\mathcal V''(\theta_*)=2k.
\end{equation}
The quotient extends smoothly at $\theta_*$ because $U$ has a
simple zero there and $\mathcal V'=-f$ vanishes there. Throughout
the northern graph we have $S=\sin r>0$, and differentiating
$\theta_r=\tan\alpha/S$ using~\eqref{eq:profile-system} gives
\begin{equation}\label{eq:angular-graph}
 \theta_{rr}+\bigl((m+1)\cot r+d(r)\bigr)\theta_r
 = f(\theta)(S^{-2}+\theta_r^2),
 \qquad d(r)=m\cot r\,\tan^2\alpha .
\end{equation}
The identity $U''=-fU'$ cancels the last quadratic term, so
$u(r)=U(\theta(r))$ solves
$u_{rr}+((m+1)\cot r+d)u_r+\mathcal C S^{-2}u=0$.
Set $\nu=(k+2)/2$, so $2\nu=m+1$. Then $y=S^\nu u$ satisfies
\begin{equation}\label{eq:transformed}
 y_{rr}+d(r)y_r+c(r)y=0,\qquad
 c(r)=\nu^2+\bigl(\mathcal C(\theta(r))-\nu(\nu-1)\bigr)S^{-2}
             -\nu d(r)\cot r .
\end{equation}
The coefficients are continuous up to the equator and $d\geq0$.
Since $U$ is strictly increasing with $U(\theta_*)=0$, the signs
and zeros of $y$ are those of $\theta-\theta_*$.

Put $\rho_1=\cos^2r_1$ and $\sigma=\cos^2\alpha(r_1)$. By
Lemma~\ref{lem:first-crossing}, $0<\sigma<1$, and $\rho_1=J_1\sigma$.
Monotonicity of $K=\Phi\cos\alpha$ on the northern segment gives
$K\geq K(r_1)=\sqrt\sigma$. Both factors are at most one, so
\begin{equation}\label{eq:damping}
 \cos^2\alpha\geq\sigma,\qquad e^{-\mathcal V}\geq\sqrt\sigma,
 \qquad
 0\leq d(r)\leq D_*:=m\sqrt{\frac{\rho_1}{1-\rho_1}}\,(\sigma^{-1}-1)
 \quad(r_1\leq r\leq\pi/2).
\end{equation}
For an upper bound $c(r)\leq\omega^2$ on the same interval put
\begin{equation}\label{eq:scaled}
 Y=\sqrt{\rho_1}\,\omega,\qquad P_1=\sqrt{\rho_1}\,D_*,
 \qquad H=\frac{\pi/2-r_1}{\sqrt{\rho_1}}
           =\frac{\arcsin\sqrt{\rho_1}}{\sqrt{\rho_1}}.
\end{equation}
If $y$ has a second zero at or before the equator, choose its
first such zero $r_2$. We have
$y_r(r_1)=\sin^\nu(r_1)U'(\theta_*)\theta_r(r_1)>0$ and $y>0$
on $(r_1,r_2)$. Applying Lemma~\ref{lem:return} and using
$r_2-r_1\leq\pi/2-r_1$ gives the necessary inequality
\begin{equation}\label{eq:necessary-distance}
 H\geq\frac{\pi}{2Y}+\frac{\pi^2}{2(\pi Y+P_1)}.
\end{equation}

\section{Angular separation for equal factors}\label{sec:separation}

\begin{theorem}[Angular separation]\label{thm:shooting-separation}
For every $n\geq4$ and every $a\in(0,\pi/2)$, the regular northern lower
cap for $p=q=n$ with initial radius $a$ satisfies
\begin{equation}\label{eq:shooting-separation}
 \Theta_{n,n}(a)>\frac{\pi}{4}.
\end{equation}
\end{theorem}

For $p=q=n$, let $\chi=\cos(2\theta)$. Then
$\Phi=\sin^{n-1}(2\theta)$ and~\eqref{eq:angular-change} gives
$U(\theta)=-U_n(\chi)/2$ and $\mathcal C(\theta)=4(n-1)H_n(\chi)$, where
\[
 U_n(\chi)=\int_0^\chi (1-t^2)^{-n/2}\dd t,\qquad
 H_n(\chi)=\frac{\chi(1-\chi^2)^{-n/2}}{U_n(\chi)},\qquad H_n(0)=1.
\]

Since $\nu=n$, \eqref{eq:transformed} becomes
\begin{equation}\label{eq:b-coefficient}
 c=n^2-(n-1)(n-4)S^{-2}+4(n-1)(H_n-1)S^{-2}-nd\cot r.
\end{equation}

\begin{lemma}[An estimate for $H_n$]\label{lem:H-bound}
For $n\geq3$ and $|\chi|<1$,
\begin{equation}\label{eq:H-bound}
 1\leq H_n(\chi)\leq(1-\chi^2)^{-n/3}.
\end{equation}
\end{lemma}

\begin{proof}
The ratio $U_n(\chi)/\chi=\int_0^1(1-\chi^2s^2)^{-n/2}\dd s$ is
smooth, positive and even, and is at most $(1-\chi^2)^{-n/2}$.
For the upper bound put $\beta=n/3-1\geq0$. The tangent inequality
$(1-z)^{-\beta}\geq1+\beta z$, applied with $z=\chi^2$, gives
\[
 U_n'(\chi)\geq(1-\chi^2)^{-n/6-1}(1+\beta\chi^2)
   =\frac{\dd}{\dd\chi}\bigl[\chi(1-\chi^2)^{-n/6}\bigr].
\]
Integration from $0$ to $\chi>0$ proves the upper bound. Evenness
and continuity cover the remaining values of $\chi$.
\end{proof}

For completeness, the estimate $H_n\leq1+(n/3)\chi^2(1-\chi^2)^{-n/2}$
continues to hold for $n\geq2$. For $n\geq3$ it follows from~\eqref{eq:H-bound}
and $1-(1-z)^{n/3}\leq nz/3$ with $z=\chi^2$. For $n=2$ it follows from
$U_2(\chi)/\chi=\sum_{j\geq0}\chi^{2j}/(2j+1)\geq(1-\chi^2/3)^{-1}$,
since $2j+1\leq3^j$.

\begin{proof}[Proof of Theorem~\ref{thm:shooting-separation}]
Let $r_1$ be the first crossing of $\pi/4$. We compare the remaining
radial distance with the distance required for a second crossing.
Put $\lambda=n/[3(n-1)]\leq4/9$ and $\varepsilon=1-\sigma$. After $r_1$,
\eqref{eq:damping} gives $(1-\chi^2)^{n-1}=\Phi^2\geq\sigma$, so
$H_n\leq\sigma^{-\lambda}$. Using $1\leq S^{-2}\leq(1-\rho_1)^{-1}$ and $n\geq4$
in~\eqref{eq:b-coefficient}, we may take
$\omega^2=5n-4+4(n-1)(\sigma^{-\lambda}-1)/(1-\rho_1)$ in~\eqref{eq:scaled}.
Proposition~\ref{prop:first-crossing} gives $\rho_1=J_1\sigma<t_n\sigma$
with $t_n=3/[2(n-1)]\leq1/2$. Concavity gives
$\sigma^{1-\lambda}-\sigma\leq\lambda\varepsilon$. Thus
\begin{align*}
 Y^2&\leq (5n-4)t_n\sigma+4(n-1)t_n
        \frac{\sigma^{1-\lambda}-\sigma}{1-t_n\sigma}
      \leq8\sigma+\frac{16}{3}\varepsilon=8(1-\varepsilon/3),
\end{align*}
since $(5n-4)t_n\leq8$ and $4(n-1)t_n=6$. Likewise
$(2n-1)t_n\leq7/2$, and the positive power series for
$\arcsin x/x$ shows it is increasing for $0<x<1$. Hence
\eqref{eq:damping}--\eqref{eq:scaled} give
\begin{equation}\label{eq:universal-functions}
 P_1\leq\frac{7\varepsilon}{2\sqrt{1-\sigma/2}},\qquad
 H\leq H_0(\sigma):=\frac{\arcsin\sqrt{\sigma/2}}{\sqrt{\sigma/2}}.
\end{equation}

Let $\mathcal R$ denote the right side of~\eqref{eq:necessary-distance}
and $A=H_0(1)=\pi/(2\sqrt2)$. We have
$Y/(2\sqrt2)\leq\sqrt{1-\varepsilon/3}\leq1-\varepsilon/6$. Applying
$1/x\geq2-x$ to $Y/(2\sqrt2)$ and $(Y+P_1/\pi)/(2\sqrt2)$ gives
\[
 \mathcal R\geq A+\varepsilon\left(\frac A6-
             \frac7{16\sqrt2\sqrt{2-\sigma}}\right).
\]
The series for $H_0$ has positive coefficients and starts with
$1+\sigma/12+3\sigma^2/160+5\sigma^3/896$. Hence
$H_0(\sigma)\leq1+\sigma/12+(A-13/12)\sigma^2$ and $A>31/28$.
It follows that
\[
 \frac{\mathcal R-H_0(\sigma)}{1-\sigma}\geq
 \frac{7A}{6}-1+\left(A-\frac{13}{12}\right)\sigma
                    -\frac7{16\sqrt2\sqrt{2-\sigma}}.
\]
The right side is concave on $[0,1]$. Its endpoint values exceed $7/96$
and $1/336$, respectively, using $7/(16\sqrt2)<5/16$.
Consequently $\mathcal R>H_0(\sigma)\geq H$ for every $0<\sigma<1$.
This contradicts~\eqref{eq:necessary-distance} for any second crossing
at or before the equator. The first crossing has $\theta_r(r_1)>0$ by
Lemma~\ref{lem:first-crossing}, so the cap arrives above $\pi/4$.
\end{proof}

\section{Angular separation for unequal factors}\label{sec:unequal}

Take $p,q\geq4$ and $p\ne q$, hence $k\geq7$. Write $a=p-1$ and
$b=q-1$, and use the phase variables $J,R,W,\delta$ from
\eqref{eq:J-system}--\eqref{eq:R-system}.

\subsection{The first-crossing comparison}\label{subsec:asym-compare}

\begin{proposition}[First-crossing bound for unequal factors]\label{prop:asym-first}
At the first angular crossing, with $\alpha_1=\alpha(r_1)$, one has
\begin{equation}\label{eq:J-bound}
 J_1=\frac{\cos^2 r_1}{\cos^2\alpha_1}<\frac{T_k}{k},\qquad
 T_k=\begin{cases}
 14/5,&k=7,\\
 13/5,&k\geq8 .
 \end{cases}
\end{equation}
\end{proposition}

\begin{proof}
By~\eqref{eq:phase-cap-limits}, $J\to+\infty$ at the cap and
$R\to(k+1)b/[k(b+1)]$. At the first crossing $R=0$, $J=J_1$.
Set
\begin{equation}\label{eq:rational-barrier}
 e=6/k,\qquad B=\frac{13}{20}+\frac9{40}e,\qquad \gamma=\frac12+\frac e8,
 \qquad t=\frac{T_k}{k},\qquad \Psi(J)=B\frac{J-t}{J-\gamma t}\quad(J\geq t).
\end{equation}
The cap limit of $R$ in~\eqref{eq:phase-cap-limits} is at least $3/4+e/8>B$, since $b\geq3$ and $e\leq6/7$. We show that $R_x-\Psi'(J)J_x>0$ on $R=\Psi(J)$.

At a contact use $u=R/B\in[0,1)$, $M=kJ$, $w=kW$, and $Z=J\Psi'(J)$. Then
\begin{equation}\label{eq:MZ}
 M=T_k\frac{1-\gamma u}{1-u},\qquad Z=\frac{B(1-u)(1-\gamma u)}{1-\gamma},\qquad 0\leq w\leq M.
\end{equation}
The relation $\cos(2\theta)=\delta+R\sqrt W\sin(2\theta)$ gives, by solving for the positive reciprocal,
\[
 \frac{1}{\sin(2\theta)}=
 \frac{\sqrt{1-\delta^2+R^2 W}+\delta R\sqrt W}{1-\delta^2}.
\]
Let $\delta_+=\max(0,\delta)$. If $\delta\geq0$, bound the square root by $\sqrt{1-\delta^2}+R\sqrt W$. If $\delta<0$, the extra term $-2\delta RW/v$ in~\eqref{eq:R-system} is nonnegative. These observations give
\begin{equation}\label{eq:odd-term}
 -\frac{2\delta RW}{v}\geq
 -\frac{2\delta_+}{\sqrt{k(1-\delta_+^2)}}R\sqrt w
 -\frac{2\delta_+}{k(1-\delta_+)}R^2w.
\end{equation}
Since $\delta_+\leq1-e$, the square-root coefficient is at most $N=(1-e)/\sqrt{3(1-e/2)}$. Combining the last term of~\eqref{eq:odd-term} with $-2R^2W$ gives a lower bound $-R^2 w/3$, using $2/[k(1-\delta_+)]\leq1/3$. Thus~\eqref{eq:J-system}--\eqref{eq:R-system} give
\begin{equation}\label{eq:contact-bound}
 R_x-\Psi'(J)J_x\geq P+A w-NR\sqrt w,
\end{equation}
where
\[
 P=-2+R+2Z+M\bigl[R(1-R)-eZ/3\bigr],\qquad
 A=2Z(1-R)-R^2/3+e(R+4Z)/6.
\]
Take $L=1/125+(23/20-3e/5)(B-R)>0$. Completing the square gives $N\sqrt w\leq Lw+N^2/(4L)$. The right side of~\eqref{eq:contact-bound} is bounded below by an affine function of $w$ with endpoint values
\begin{equation}\label{eq:Fj}
 F_j=P-\frac{R(1-e)^2}{12(1-e/2)L}+jM(A-LR),\qquad j=0,1.
\end{equation}
Appendix~\ref{app:phase} verifies $F_j>0$ for $e\in[0,3/4]$ with $T_k=13/5$ and for $e=6/7$ with $T_k=14/5$. These ranges cover all $k\geq7$.

If $J_1\geq t$, then $J\geq t$ throughout the preceding interval by monotonicity. Near the initial cap $R>\Psi(J)$, whereas at $r_1$ one has $R=0\leq\Psi(J)$. The first contact, including a contact at $r_1$, would have $R_x-\Psi'(J)J_x\leq0$. The strict sign just proved gives a contradiction and establishes~\eqref{eq:J-bound}.

\end{proof}

\subsection{Coefficient and distance estimates for \texorpdfstring{$k\geq7$}{k at least 7}}\label{subsec:asym-return}

For a bound $\mathcal C(\theta(r))\leq C_*$ on $[r_1,\pi/2]$,
equation~\eqref{eq:transformed} gives $c(r)\leq\omega^2$ with
\begin{equation}\label{eq:omega}
 \omega^2=\nu+C_*+\frac{\rho_1}{1-\rho_1}
     [C_*-\nu(\nu-1)]_+ .
\end{equation}
Here $1\leq S^{-2}\leq(1-\rho_1)^{-1}$ and $-\nu d\cot r\leq0$.

For $a,b\geq3$, the bound~\eqref{eq:damping} gives
\begin{equation}\label{eq:Caverage}
 \sigma\mathcal C(\theta(r))\leq
 \sqrt\sigma\max_{\zeta\text{ between }\theta_*\text{ and }\theta(r)}\mathcal V''(\zeta).
\end{equation}
Indeed, $|U(\theta)|\geq|\theta-\theta_*|$, $e^{\mathcal V(\theta)}\leq\sigma^{-1/2}$, and $\mathcal V'(\theta_*)=0$. Convexity yields $2\mathcal V(\zeta)\leq-\log\sigma$ for each intermediate $\zeta$. At such an angle set $a_1=\cos^2\zeta/(a/k)$ and $b_1=\sin^2\zeta/(b/k)$. Then $aa_1+bb_1=k$ and
\[
 2\mathcal V(\zeta)=a(a_1-1-\log a_1)+b(b_1-1-\log b_1),\qquad
 \mathcal V''(\zeta)=k(a_1^{-1}+b_1^{-1}).
\]
At least one reciprocal is at most one. For every $t>0$,
\[
 t^{-1}\leq\frac{\exp(1)}{\sqrt3}\exp\!\left[\tfrac32(t-1-\log t)\right],
\]
by maximizing the difference of the logarithms at $t=1/3$. The prefactor is less than $8/5$, since $\exp(1)<11/4$ by summing the exponential series through degree three and bounding the remaining terms by a geometric series. As $a,b\geq3$, the other reciprocal is at most $(8/5)\sigma^{-1/2}$. This proves $\sigma\mathcal C\leq k(\sqrt\sigma+8/5)$.

For $7\leq k\leq9$ we also use the sharper bound obtained from $E(t)=e^{-\mathcal V(\zeta)}\mathcal V''(\zeta)/k$, where $t=\cos(2\zeta)$. Up to a positive constant,
\[
 E(t)=(1+t)^{a/2-1}(1-t)^{b/2-1}(1-\delta t).
\]
Thus $E(\delta)=2$, $(\log E)'(\delta)=\delta/(1-\delta^2)$, and $(\log E)''(t)\leq-1$. For the last inequality use $a/2-1,b/2-1\geq1/2$ and $\tfrac12[(1+t)^{-2}+(1-t)^{-2}]\geq1$. Maximizing the resulting quadratic upper bound for $\log E$ gives
\[
 E(t)\leq2\exp\!\left(\frac{\delta^2}{2(1-\delta^2)^2}\right).
\]
For $k=7$ one has $|\delta|=1/7$. For $8\leq k\leq9$ one has $|\delta|\leq1/3$. Using $\exp(s)\leq(1-s)^{-1}$ for $0\leq s<1$, the bounds become $2/(1-49/4608)<81/40$ and $2/(1-9/128)<13/6$, respectively. Since $\sqrt\sigma\leq e^{-\mathcal V(\zeta)}$ at intermediate angles, these bounds also apply in~\eqref{eq:Caverage}. We can thus take $C_*=kL_*(\sigma)/\sigma$, where
\begin{equation}\label{eq:L-star}
 L_*(\sigma)=\begin{cases}
 \min\{\sqrt\sigma+8/5,81/40\},& k=7,\\
 \min\{\sqrt\sigma+8/5,13/6\},&8\leq k\leq9,\\
 \sqrt\sigma+8/5,&k\geq10.
 \end{cases}
\end{equation}

Use $k_0=7,8,10$ in the three respective ranges of~\eqref{eq:L-star} and set $t_0=T_k/k_0$, with $T_k$ as in~\eqref{eq:J-bound}. The bound $\rho_1\leq(T_k/k)\sigma$, together with~\eqref{eq:omega} and~\eqref{eq:scaled}, gives
\begin{align}
 Y^2&\leq T_k\left[\left(\tfrac12+\tfrac1{k_0}\right)\sigma+L_*(\sigma)
  +\frac{t_0\sigma}{1-t_0\sigma}\left(L_*(\sigma)-\tfrac{k_0+2}{4}\sigma\right)_+\right],\label{eq:Yupper}\\
 P_1&\leq\frac{(1+1/k_0)T_k(1-\sigma)}{\sqrt{1-t_0\sigma}},\qquad
 H\leq\frac{\arcsin\sqrt{t_0\sigma}}{\sqrt{t_0\sigma}}.\label{eq:PHupper}
\end{align}
Here $\nu/k=1/2+1/k$, $\nu(\nu-1)/k=(k+2)/4$, and $\arcsin\sqrt z/\sqrt z$ is increasing on $0\leq z<1$ by its power series. Appendix~\ref{app:distance} verifies that~\eqref{eq:Yupper}--\eqref{eq:PHupper} give the strict reverse of~\eqref{eq:necessary-distance} throughout $0<\sigma<1$.

\begin{theorem}[Angular separation for unequal factors]\label{thm:asym}
For $p,q\geq4$, $p\ne q$ and $0<r_0<\pi/2$,
$\Theta_{p,q}(r_0)>\theta_{p,q}$.
\end{theorem}

\begin{proof}
The strict reverse of~\eqref{eq:necessary-distance} excludes a
second crossing. Since the first crossing is toward increasing
$\theta$, the angle is strictly above $\theta_{p,q}$ at the equator.
\end{proof}

\section{Completion of the proof}\label{sec:all-completion}

\begin{proof}[Proof of Theorem~\ref{thm:main}]
For $p,q\geq4$, Theorem~\ref{thm:shooting-separation} or
Theorem~\ref{thm:asym}, according to whether the factors are equal
or unequal, gives $\Theta_{p,q}(r_N)>\theta_{p,q}$ and
$\Theta_{q,p}(r_S)>\theta_{q,p}$. Since
$\theta_{p,q}+\theta_{q,p}=\pi/2$, the two lower caps cannot
match at the equator by Proposition~\ref{prop:matching}.
Exchanging the block order identifies the results in the two
orders of each pair.
\end{proof}

\appendix

\section{Rational inequalities for the phase comparison}\label{app:phase}

We prove the two endpoint inequalities $F_j>0$ in~\eqref{eq:Fj}, $j=0,1$.
Put $R=Bu$ and clear the denominators by setting
\[
 H_j=(1-u)(1-\gamma)(1-e/2)L F_j .
\]
The multiplier is positive on the contact set $0\le u<1$.
For $k\ge8$ write $e=3\xi/4$ with $0\le\xi\le1$ and take $T_k=13/5$;
for $k=7$ take $e=6/7$ and $T_k=14/5$. Substitution from
\eqref{eq:rational-barrier}--\eqref{eq:MZ} and~\eqref{eq:Fj} gives a
polynomial $H_j(\xi,u)$ of degree at most $m=4+j$ in $u$ and at most
$n=7+j$ in $\xi$ ($n=0$ for $k=7$). In particular $H_j$ extends to $u=1$.

Divide $[0,1]$ into eight equal intervals and write $u=(\ell+t)/8$,
where $0\le\ell\le7$ is an integer and $0\le t\le1$.
Let $d^{(\ell)}_{ab}=[\xi^a t^b]H_j(\xi,(\ell+t)/8)$ and
$B_i^n(x)=\binom ni x^i(1-x)^{n-i}$. The expansion on each interval is
\begin{equation}\label{eq:bernstein}
\begin{aligned}
 H_j\bigl(\xi,(\ell+t)/8\bigr)
   &=\sum_{i=0}^n\sum_{h=0}^m c^{(\ell)}_{ih} B_i^n(\xi)B_h^m(t),\\
 c^{(\ell)}_{ih}
   &=\sum_{a=0}^i\sum_{b=0}^h d^{(\ell)}_{ab}
       \frac{\binom ia}{\binom na}\frac{\binom hb}{\binom mb} .
\end{aligned}
\end{equation}
Indeed, the binomial theorem gives
$x^a=\sum_{i=a}^n\binom ia B_i^n(x)/\binom na$.
The following table gives the least coefficient in~\eqref{eq:bernstein},
computed over $0\le\ell\le7$, $0\le i\le n$, $0\le h\le m$.
\begin{center}
\begin{tabular}{@{}ccccc@{}}
\toprule
Range & $j$ & Minimizing $(\ell,i,h)$ & $\min c^{(\ell)}_{ih}$ & Lower bound $h_*$\\
\midrule
$k\ge8$ & 0 & $(4,7,3)$ & $635637173587/2061584302080000$ & $3/10000$\\
$k\ge8$ & 1 & $(7,8,5)$ & $5468333/122880000000$ & $1/25000$\\
$k=7$   & 0 & $(4,0,3)$ & $750808339/5782683648000$ & $1/8000$\\
$k=7$   & 1 & $(7,0,5)$ & $207031/11254687500$ & $1/60000$\\
\bottomrule
\end{tabular}
\end{center}
In each row the least coefficient exceeds $h_*$. The products
$B_i^n(\xi)B_h^m(t)$ are nonnegative and sum to one on the closed unit
square, so $H_j>h_*$ on every interval. Division by the positive
multiplier gives $F_j>0$ throughout the contact set.

\section{Quadratic bounds for the distance comparison}\label{app:distance}

Put $s=\sigma$ and $\pi_0=157/50<223/71<\pi$. Convexity of the
reciprocal gives
\[
 \frac{\pi}{2Y}+\frac{\pi^2}{2(\pi Y+P_1)}
 \geq \frac{\pi}{Y+P_1/(2\pi)}.
\]
It thus suffices to show $Y+P_1/(2\pi_0)<\pi_0/H$.

For $0\leq z\leq 2/5$, the series for $\arcsin\sqrt z/\sqrt z$
(with value $1$ at $z=0$) has decreasing positive coefficients, so
\[
 \frac{\arcsin\sqrt z}{\sqrt z}
 \leq 1+\frac z6+\frac{3z^2}{40(1-z)}\leq\frac1{1-z/5}.
\]
Clearing denominators in the second inequality gives
$z(11z^2+45z-20)\leq0$, since the quadratic is increasing and is
negative at $2/5$. Also $(1-z)^{-1/2}\leq(1-z/2)/(1-z)$ by
$\sqrt{1-z}\leq1-z/2$.

In the table below, $T=T_k$, $t=T/k_0$, and $L(s)$ is an affine upper
bound for $L_*(s)$ in~\eqref{eq:L-star}; the last row uses
$\sqrt s\leq(1+s)/2$. In each row $L(1)\leq(k_0+2)/4$, so
$[L(s)-(k_0+2)s/4]_+\leq L(0)(1-s)$. Set $K=(1+1/k_0)T$ and
\[
 X(s)=T\bigl\{[(1/2+1/k_0)s+L(s)](1-ts)+tsL(0)(1-s)\bigr\}.
\]
Since $ts\leq2/5$, \eqref{eq:Yupper}--\eqref{eq:PHupper} now give
\[
 (1-ts)Y^2\leq X(s),\qquad
 (1-ts)P_1\leq K(1-s)(1-ts/2),\qquad H^{-1}\geq1-ts/5.
\]
With $Q=27/10$, use $Y\leq(Q+Y^2/Q)/2$. It remains to prove
positivity of the quadratic
\begin{equation}\label{eq:distance-certificate}
 D(s)=100\left\{(1-ts)\left[\pi_0(1-ts/5)-\frac Q2\right]
 -\frac{X(s)}{2Q}-\frac{K(1-s)(1-ts/2)}{2\pi_0}\right\}.
\end{equation}
Write $D(s)=c_0+c_1s+c_2s^2$. Substitution gives the following
coefficient floors and the minimum on $\mathbb R$ of the resulting
quadratic lower bound $d_0+d_1s+d_2s^2$, where $d_i=\lfloor c_i\rfloor$.
\[
\begin{array}{c|c|c|c|rrr|c}
 k & k_0 & T & L(s) & d_0 & d_1 & d_2 & d_0-d_1^2/(4d_2)\\ \hline
 7           &7 &14/5 &81/40     &23&-69&55&299/220\\
 8\leq k\leq9&8 &13/5 &13/6      &28&-55&42&1679/168\\
 k\geq10     &10&13/5 &21/10+s/2 &32&-65&38&639/152
\end{array}
\]
All three minima are positive. As $s\geq0$, each lower bound applies
to $D(s)$, giving the strict reverse of~\eqref{eq:necessary-distance}.

\end{document}